\documentclass[12pt,a4paper]{article}
\usepackage[T1]{fontenc}
\usepackage[utf8]{inputenc}
\usepackage[english]{babel}
\usepackage{lmodern,microtype}
\usepackage[left=24mm,right=24mm,top=26mm,bottom=25mm,headheight=16pt,headsep=9mm]{geometry}
\usepackage{setspace}
\usepackage{amsmath,amssymb,amsthm}
\numberwithin{equation}{section}
\newtheoremstyle{plainspaced}{9pt}{9pt}{\itshape}{}{\bfseries}{.}{.6em}{}
\theoremstyle{plainspaced}
\newtheorem{theorem}{Theorem}

\newtheorem{lemma}{Lemma}[section]
\newtheorem{proposition}[lemma]{Proposition}
\newtheorem{corollary}[lemma]{Corollary}
\theoremstyle{definition}
\newtheorem{definition}[lemma]{Definition}
\newtheorem*{remark}{Remark}
\newcommand{\Div}{\mathrm{Div}}
\newcommand{\Pcal}{\mathcal P}
\newcommand{\met}{\mathrm{Met}}
\newcommand{\GL}{\mathrm{GL}}
\newcommand{\SO}{\mathrm{SO}}
\newcommand{\ip}{\mathbin{\cdot}}
\newcommand{\R}{\mathbb{R}}
\usepackage{titlesec}
\titleformat{\section}{\normalfont\large\scshape\centering}{\thesection.}{.65em}{}
\titlespacing*{\section}{0pt}{1.4\baselineskip}{.7\baselineskip}
\titleformat{\subsection}{\normalfont\normalsize\bfseries}{\thesubsection.}{.6em}{}
\titlespacing*{\subsection}{0pt}{1.05\baselineskip}{.48\baselineskip}
\usepackage{fancyhdr}
\newcommand{\shorttitle}{Lovelock's theorem at third order}
\usepackage[hidelinks,hyperfootnotes=false,bookmarksnumbered=true]{hyperref}
\allowdisplaybreaks[1]
\hypersetup{
  pdftitle={Lovelock's theorem at third order},
  pdfsubject={Natural divergence-free tensors of pseudo-Riemannian metrics},
  pdfkeywords={Lovelock theorem, natural tensors, orthogonal invariants, metric jets, orientation},
  pdfdisplaydoctitle=true
}
\newcommand{\paperauthors}{Alberto Navarro and José Navarro}
\newcommand{\paperaffiliations}{}
\newcommand{\paperemails}{}
\newcommand{\papertitle}{Lovelock's theorem at third order}
\title{\papertitle}
\author{\paperauthors}
\date{}
\hypersetup{pdfauthor={\paperauthors}}
\newcommand{\cR}{\mathcal R}
\newcommand{\cC}{\mathcal C}
\newcommand{\Lie}{\mathcal L}
\newcommand{\eps}{\varepsilon}
\newcommand{\dd}{\mathrm d}
\DeclareMathOperator{\Sym}{Sym}
\DeclareMathOperator{\tr}{tr}
\DeclareMathOperator{\Span}{span}
\DeclareMathOperator{\vol}{vol}
\newcommand{\doi}[2]{\href{https://doi.org/#1}{#2}}
\begin{document}
\setlength{\abovedisplayskip}{8pt plus 2pt minus 3pt}
\setlength{\belowdisplayskip}{8pt plus 2pt minus 3pt}
\setlength{\abovedisplayshortskip}{4pt plus 1pt}
\setlength{\belowdisplayshortskip}{5pt plus 2pt minus 2pt}
\begin{center}
{\Large\scshape \papertitle\par}
\ifx\paperauthors\empty\else
  \vspace{1em}{\small\MakeUppercase{\paperauthors}\par}
\fi
\ifx\paperaffiliations\empty\else
  \vspace{.4em}{\small\paperaffiliations\par}
\fi
\ifx\paperemails\empty\else
  \vspace{.4em}{\small\ttfamily\paperemails\par}
\fi
\end{center}
\thispagestyle{plain}

\begin{abstract}
A well-known theorem of Lovelock gives a basis of the vector space of
second-order natural symmetric divergence-free two-tensors associated
with a pseudo-Riemannian metric. We prove that the same tensors form
a basis at third order, in any dimension and signature, if naturality
is required with respect to all local diffeomorphisms. Neither
polynomiality nor the existence of a Lagrangian is assumed.

We follow the method of our 2011 proof, which is essentially that
of Lovelock. In that paper we used the invariant theory of the
orthogonal group to simplify his original argument. Here we deduce
the highest-order Helmholtz identity from naturality and the vanishing
of the divergence. Successive differentiation then reduces the problem
to a vanishing lemma for orthogonal invariants which may be of
independent interest.

On oriented manifolds there are no new tensors in dimensions one and
two. In dimension three we recover the Cotton--York tensor. In
dimension four the only additional generator is the Euler tensor of
the cubic in the curvature considered by Lovelock in 1969. We give an
explicit formula for this tensor. The oriented problem remains open
in higher dimensions.

Finally, we show that the hypothesis of symmetry is essential in
every dimension $n\geq 4$.
\end{abstract}

\begingroup
\renewcommand{\thefootnote}{}
\endgroup
\setcounter{footnote}{0}
\pdfbookmark[1]{Contents}{contents}
\begingroup
\setlength{\parskip}{0pt}
\setstretch{1.02}
\tableofcontents
\endgroup
\newpage

\section{Introduction and main results}\label{sec:main}

Let $X$ be a smooth manifold and let $g$ be a pseudo-Riemannian metric
on $X$. The metric itself and its Einstein tensor are perhaps the
simplest examples of symmetric and divergence-free $(0,2)$-tensors
naturally associated with $g$.

A classical theorem of D.~Lovelock \cite{L70,L71} gives a basis of the
vector space of all such tensors whose value at a point depends only
on the metric and its first and second derivatives at that point. The
question we consider in this paper is the following.

\begin{quote}
\itshape Do we obtain any new tensors if we also allow third
derivatives of the metric?
\end{quote}

We shall see that the answer is negative, whatever the dimension of
the manifold and the signature of the metric (Theorem~\ref{th:n}).

There is, however, a distinction which is immaterial at second order.
On oriented manifolds we may require naturality only with respect to
local diffeomorphisms preserving the orientation. The answer is then
affirmative already in dimensions three and four. In dimension three
we have the Cotton--York tensor and in dimension four a tensor
obtained by Lovelock in 1969 \cite{L69} on varying a certain cubic
in the curvature.

We shall prove that, in either dimension, these are the only new
tensors, up to a constant factor and the addition of a tensor of
order at most two (Theorems~\ref{th:4} and~\ref{th:oriented}).
In particular, we do not assume that the tensors are Euler tensors
of Lagrangians of order two, or even that they are variational.

\subsection{Natural tensors}

In what follows, we fix a dimension $n$ and a signature. For any
smooth $n$-dimensional manifold $X$, let $\met(X)$ denote the bundle
of metrics of the given signature.

\begin{definition}\label{d:natural}
A natural symmetric two-tensor of order at most $r$ is a family of
smooth bundle maps
\[
 E_X:J^r\met(X)\longrightarrow \Sym^2T^*X,\qquad
 E_X(j^r_xg)=E(g)_x,
\]
commuting with pullback by all local diffeomorphisms. In the oriented
case we associate a tensor $E(g,o)$ with a metric $g$ and an
orientation $o$, and require
\[
                 E(\phi^*g,\phi^*o)=\phi^*E(g,o)
\]
for every local diffeomorphism $\phi$.

We identify covariant and contravariant tensors by means of $g$.
We say that $E$ is divergence-free if $\nabla_a E^{ab}=0$ identically
for every metric, where $\nabla$ is its Levi-Civita connection.
\end{definition}

We use the usual notion of a natural operator of finite order
\cite{KMS}. In particular, we require smoothness on the whole jet
bundle, including the jets of flat metrics. We do not assume
polynomial dependence on the derivatives of the metric.

Our conventions for the curvature are
\[
 [\nabla_c,\nabla_d]v^a=R^a{}_{bcd}v^b,\qquad
 R_{bd}=R^a{}_{bad},\qquad G_{ab}=R_{ab}-\tfrac12 Rg_{ab}.
\]
We write $\mu_g$ for the metric density and, if an orientation is
given, $\vol_g$ for the volume form.

\subsection{The main results}

\begin{theorem}\label{th:n}
In dimension $n\ge1$, for any fixed signature, every natural
symmetric divergence-free $(0,2)$-tensor of order at most three
has order at most two, provided naturality is required with respect
to all local diffeomorphisms.

A basis of this vector space is given by the Lovelock tensors
$L_j$, $0\le 2j<n$, defined by
\begin{equation}\label{eq:lov}
 (L_j)^a{}_b=2^{-j}
 \delta^{a\,i_1 k_1\cdots i_j k_j}_{b\,p_1 q_1\cdots p_j q_j}
 \prod_{\nu=1}^j R^{p_\nu q_\nu}{}_{i_\nu k_\nu}.
\end{equation}
\end{theorem}

The generalized delta is the determinant of Kronecker symbols. On
lowering the first index, we have $L_0=g$ and $L_1=-2G$. For $n=1,2$
we obtain only the multiples of the metric.

In particular, in dimension four we obtain the linear combinations
of $g$ and $G$. For this dimension the proof is especially simple
and will be given at the end of Section~\ref{sec:leading}.

At second order, for naturality under all local diffeomorphisms, the
hypothesis of symmetry was removed by Lovelock \cite{L72} in dimension
four and by Navarro \cite[Theorem~5.3]{N} in arbitrary dimension.
At third order it is essential in every dimension $n\ge4$, as we
shall see in Section~\ref{sec:nonsymmetric}.

Let us now consider an oriented four-dimensional manifold. In
order to describe Lovelock's tensor \cite{L69}, let $\star$ be the
Hodge operator on two-forms and let $(\cR F)_{ab}=\tfrac12 R_{ab}{}^{cd}F_{cd}$ denote
the curvature operator. We define a differential invariant $\cC$ and a
natural tensor $H$ by the formulae
\begin{equation}\label{eq:var}
 \cC=\tr_{\Lambda^2}\big((\star\cR)^3\big),\qquad
 \delta\!\int\cC\,\mu_g=-\int H^{ab}\delta g_{ab}\,\mu_g .
\end{equation}
The trace is taken on the six-dimensional space of two-forms and the
operators are composed from right to left. As usual, variations have
compact support in the interior of the domain of integration, which
may be a closed manifold. We give a local expression for $H$ in
Section~\ref{sec:four}.

\begin{theorem}\label{th:4}
On oriented four-manifolds the tensors
\[
                       g,\quad G,\quad H
\]
form a basis of the vector space of natural symmetric divergence-free
$(0,2)$-tensors of order at most three, for any fixed signature.
Here $H$ is Lovelock's tensor \cite{L69}, normalized as in
\eqref{eq:var}. It changes sign on reversing the orientation and is
quadratic in the third derivatives of the metric.
\end{theorem}

Lovelock considered Lagrangians of order at most two whose Euler
equations have order at most three. We shall see that the same list
is obtained by imposing the condition on the order of the equations
alone, provided they are natural, symmetric and divergence-free.

\subsection{The method of proof}

Let us briefly recall the argument of \cite{NN}. We differentiate a
second-order natural tensor with respect to the second derivatives of
the metric. The vanishing of the divergence imposes a symmetry on the
indices of the tensor so obtained. By successive differentiation, the
determination of the homogeneous tensors of degree $j$ in these
derivatives is reduced to computing the invariants of the orthogonal
group $O$ in a certain vector space $\Div^j$. In \cite[Theorem~1.11
and Lemma~2.2]{NN} we proved that
\[
 \dim(\Div^j)^O=
 \begin{cases}
  1 & \text{if } 2j<n,\\
  0 & \text{if } 2j\ge n .
 \end{cases}
\]
For the sake of completeness we give in Section~\ref{sec:two} a short
proof of Lovelock's theorem. As a by-product we obtain that, at
second order, the choice of an orientation gives rise to no further
tensors.

Let us now differentiate with respect to the \emph{third} derivatives
of the metric. This amounts to taking the tensorial derivative of
highest order in the sense of Anderson \cite{A84}. By a lemma of
Anderson and Pohjanpelto \cite[Lemma~9]{AP}, the vanishing of the
divergence again implies polynomial dependence on these derivatives.

Here a difficulty arises. If the polynomial has degree $m>0$, on
differentiating $m$ times we are left with a natural tensor which may
still depend on the second derivatives of the metric.

We shall prove that this dependence is also polynomial. Hence finitely
many derivatives at a flat jet determine the leading coefficient. If
we consider all local diffeomorphisms, each of these derivatives is an
orthogonal invariant.

We denote by $\Div^{d,m}$ the space of tensors having the symmetries
of such a derivative, where $d$ and $m$ indicate the number of
differentiations with respect to the second and third derivatives of
the metric, respectively (Proposition~\ref{p:inclusion}). In
Proposition~\ref{p:vanishing} we prove that
\[
                 (\Div^{d,m})^O=0\qquad (d\ge0,\ m>0).
\]
It follows that the tensor is independent of the third derivatives of
the metric.

The essential point in this computation is Lemma~\ref{l:orth}, a
result on orthogonal invariants which can be stated independently of
the theory of natural tensors. We consider an invariant which is
quadratic in each of $\ell$ vectors, alternating with respect to these
vectors and linear in one further vector. We prove that, under certain
vanishing conditions when two arguments coincide, such an invariant is
zero if $\ell\ge2$. Two examples show that the bound is sharp and that
the orthogonal group cannot be replaced by the special orthogonal
group.

Let us indicate the origin of the alternation. By the principal
Helmholtz identity, proved directly in Section~\ref{sec:skew}, the
derivative changes sign when we interchange the two indices of the
original tensor with the pair of metric indices in any of the
differentiations with respect to third derivatives. We thus obtain an
alternating form on a symmetric square (Lemma~\ref{l:alt}). In the
oriented four-dimensional case it has maximum degree. This accounts
for the single additional generator of Theorem~\ref{th:4}.

\subsection{Relation with the inverse problem}

The inverse problem for metric tensors of order three was considered
by Horndeski \cite{H75}. As pointed out in \cite[Introduction]{AP},
his proof requires an additional invariance hypothesis on the
Helmholtz expressions of order zero. In dimension three Lovelock
\cite{L76} obtained the classification, the additional generator
being the two-index form of Cotton's tensor \cite{Cotton,Al}. We recover this result in Section~\ref{sec:three}.

Anderson and Pohjanpelto \cite[Theorem~1]{AP} proved that a symmetric
third-order metric tensor density satisfying infinitesimal naturality
and the divergence identity is locally variational. Infinitesimal
naturality takes account only of the component of the identity.
Invariance under reflections is an additional condition.

In dimension four their theorem gives a natural Lagrangian for
$\mu_g E^{ab}$. Does Theorem~\ref{th:4} then follow from Lovelock's
variational classification \cite{L69}? The difficulty is that
Lovelock starts with a Lagrangian of order at most two, whereas the
inverse theorem gives no such bound. Our results have the following
consequence for Lagrangians of arbitrary finite order.
Put
\[
 \mathcal L_j=2^{-j}
 \delta^{i_1 k_1\cdots i_j k_j}_{p_1 q_1\cdots p_j q_j}
 \prod_{\nu=1}^j R^{p_\nu q_\nu}{}_{i_\nu k_\nu},
 \qquad \mathcal L_0=1,\quad \mathcal L_1=R .
\]
Two Lagrangian densities are said to be variationally equivalent if
their difference is a null Lagrangian, i.e., if they have the same
Euler tensor.

\begin{corollary}\label{c:lagrangian}
Let $\lambda$ be a Lagrangian density of a metric, smooth on the
whole jet bundle of some finite order. Suppose that its Euler
tensor has order at most three.

If $\lambda$ is natural with respect to all local diffeomorphisms,
it is variationally equivalent to a linear combination of the
Lovelock densities $\mathcal L_j\,\mu_g$, $0\le 2j<n$.

If we require naturality only with respect to orientation-preserving
local diffeomorphisms, the same conclusion holds for $n\le3$.
For $n=4$ the density $\lambda$ is then variationally equivalent to
\[
                     (a_1R-2a_0+a_2\cC)\,\mu_g .
\]
\end{corollary}
\begin{proof}
Write $\delta\int\lambda=-\int E^{ab}\delta g_{ab}\,\mu_g$.
The tensor $E$ is natural and symmetric. Taking $\delta g$ to be
the Lie derivative of $g$ with respect to a vector field with
compact support, and integrating by parts, we obtain
$\nabla_a E^{ab}=0$.

With our sign convention the Euler tensor of $\mathcal L_j\,\mu_g$
is $-L_j/2$ \cite{L71}. Indeed, on varying the curvature factors,
the terms containing the variation of the connection integrate to
zero by the differential Bianchi identity. The variation of $\mu_g$
gives the first term in the expansion of \eqref{eq:lov} along the
first row, and the variations of the inverse metrics give the $2j$
remaining terms, with the common factor $-1/2$. Thus, if
$E=\sum c_jL_j$ as in Theorem~\ref{th:n}, we may take
$-2\sum c_j\mathcal L_j\,\mu_g$.

In the oriented case we apply Theorem~\ref{th:oriented}. For
$n=1,2$ there is nothing to add. For $n=3$ we have
$E=a_0g+a_1G+cY$. Subtracting $(a_1R-2a_0)\mu_g$ from $\lambda$
we obtain a natural Lagrangian density with Euler tensor $cY$.
By \cite[Theorem~6, (2.22)]{AP}, the generalized Cotton term
in the decomposition of a natural locally variational density is determined
by a unique invariant polynomial. For the Euler expression of a
natural Lagrangian this polynomial is zero, whereas for $\mu_gY$
it is a nonzero multiple of $A\mapsto\tr(A^2)$, as recalled just
before that theorem. Hence $c=0$. Finally, for $n=4$ we have
$E=a_0g+a_1G+a_2H$ and we use \eqref{eq:var}.
\end{proof}

\section{Derivatives of natural tensors}\label{sec:two}

\subsection{The derivative of a natural tensor}

In \cite[Definition~1.5]{NN} we differentiated the equivariant map
defined by a second-order natural tensor on the space of normal
tensors. We shall use the equivalent description in terms of jets
\cite[Remark~1.6]{NN}, which applies to tensors of any order.

Let $V=T_0^*\R^n$ and put
\[
                  U_r=\Sym^2 V\otimes\Sym^r V .
\]
Let $g_r\in U_r$ denote the partial derivatives of order $r$ of a
metric at the origin. A natural tensor $E$ of order at most $r$ is
determined by its expression at the origin, i.e., by the map
\[
          (g_0,g_1,\ldots,g_r)\longmapsto E(g_0,g_1,\ldots,g_r).
\]
Indeed, we can take any point to the origin by a translation.
Moreover, once $g_0$ is fixed, the remaining arguments can be
prescribed arbitrarily, as is readily seen by taking a Taylor
polynomial for the metric.

If $r\ge1$, we call the differential of $E$ along the fibres of
$J^r\met\to J^{r-1}\met$ the \emph{derivative} of $E$. In the above
notation we have
\[
 D_rE[B]=\left.\frac{\dd}{\dd t}\right|_{t=0}
          E(g_0,\ldots,g_{r-1},g_r+tB),\qquad B\in U_r .
\]
The fibres of this projection are affine spaces. In the transformation
law for $g_r$, the terms involving higher derivatives of the change of
coordinates depend only on $g_0,\ldots,g_{r-1}$. They disappear on
differentiation and hence $D_rE$ is again a natural tensor. We also
write $D_i$ for partial differentiation with respect to $g_i$ in a
given chart.

This is the tensorial derivative of highest order considered by
Anderson \cite[pp.~340--341, (2.14)--(2.18)]{A84}. Indeed, in his
expression for the first variation take a symmetric tensor $b$ with
zero $(r-1)$-jet at the origin and $\partial^r b(0)=B$. Only the
term in $\nabla^r b$ remains, and $\nabla^r b(0)=B$. For $i<r$ the
partial derivative $D_iE$ need not be tensorial. We write $D_r^mE$
for the $m$-th derivative along the fibres.

In what follows we raise both indices of $E$. If $p\in V$, we put
$p^r=p^{\otimes r}$. We denote by $\iota_v g_r$ the contraction of
$g_r$ with a vector $v$ in one of the derivative indices.

We recall the following lemma of Anderson and Pohjanpelto, together
with its proof. For $T^{ab}=\mu_g E^{ab}$, formula \eqref{eq:div}
is their contraction identity \cite[(4.4)]{AP}, since $\mu_g$ only
depends on $g_0$.

\begin{lemma}[Anderson--Pohjanpelto {\cite[Lemma~9]{AP}}]\label{l:degree}
Let $E$ be a natural symmetric divergence-free two-tensor of order at
most $r$, where $r\ge1$. For $h\in\Sym^2V$ and $p\in V$,
\begin{equation}\label{eq:div}
 D_rE[h\otimes p^r](p,\cdot)=0 .
\end{equation}
For fixed lower arrays, $E$ is polynomial in $g_r$ of degree at most
$n-1$, with coefficients smooth in the lower arrays.
\end{lemma}
\begin{proof}
Let us vary $g_{r+1}$ in the direction $h\otimes p^{r+1}$ in the
identity $\nabla_aE^{ab}=0$. The Christoffel symbols remain unchanged
and the only contribution comes from differentiating with respect to
$g_r$. This proves \eqref{eq:div}.

Differentiating this equality successively with respect to $g_r$, and
taking into account the symmetry of the higher differentials, we
conclude that the tensor
\[
 D_r^d E[h_1\otimes p_1^r,\ldots,h_d\otimes p_d^r]
\]
vanishes on contraction with any $p_i$. For $d=n$, this tensor is zero
whenever these covectors form a basis of $V$ and hence, by continuity,
for any choice of them. As pure powers span the symmetric power,
$D_r^nE=0$ on each fibre. Taylor's formula at $g_r=0$ proves the
assertion, including the smoothness of the coefficients.
\end{proof}

For $r=2$, polarizing \eqref{eq:div} with respect to $p$ gives the
cyclic identity of \cite[Lemma~1.9]{NN}. For $r=3$ we shall make use
of a further symmetry, concerning the interchange of two pairs of
indices (Proposition~\ref{l:skew}).

\subsection{Two consequences of naturality}

We shall use two changes of coordinates, both having the identity as
differential at the origin.

Consider first the local diffeomorphism
$\phi^a(z)=z^a-\tfrac12\Gamma^a_{ij}(0)z^iz^j$. The first derivatives
of the pullback metric vanish at the origin, since, by metric
compatibility, the two terms containing $\partial^2\phi$ cancel $g_1$.
For $r=2,3$, the only term involving $g_r$ is obtained when all $r$
derivatives fall on $g\circ\phi$ and only first derivatives
$\partial\phi$ of the change of coordinates occur. Put
$F_r=(\phi^*g)_r-g_r$. For fixed $g_0$, the Christoffel symbols
at the origin are linear in $g_1$. Thus $F_2$ is quadratic in
$g_1$, and $F_3$ is the sum of a bilinear expression in $g_1,g_2$
and a cubic in $g_1$, all with coefficients smooth in $g_0$.
Naturality gives
\begin{equation}\label{eq:normal}
 E(g_0,g_1,g_2,g_3)=
 E\big(g_0,0,g_2+F_2(g_0,g_1),g_3+F_3(g_0,g_1,g_2)\big).
\end{equation}
Observe that, for fixed lower derivatives of the metric, the effect on
$g_3$ is simply a translation.

Suppose now that $g_1=0$ and consider $\phi(z)=z+v\,b(z)^3/6$, where
$b\in V$. The term $v\otimes b\, b(z)^2/2$ in the differential of this
map adds $(w\otimes b+b\otimes w)\otimes b^2$ to $g_2$, where
$w=g_0(v,\cdot)$. On the other hand, $g_3$ remains unchanged, since
all the new terms of degree three in the pullback involve $g_1$.
Varying $v$ we obtain, for any $g_2,g_3$,
\begin{equation}\label{eq:shift}
 D_2E[(w\otimes b+b\otimes w)\otimes b^2]=0 .
\end{equation}
Both diffeomorphisms preserve the orientation.

The following elementary observation will be useful on several
occasions.

\begin{lemma}[Interchange rule]\label{l:interchange}
Let $k(u,z)$ be a polynomial homogeneous of degree $r$ in each
argument. If $k(u+tz,z)=k(u,z)$ for all $t$, then
\[
                         k(z,u)=(-1)^r k(u,z).
\]
\end{lemma}
\begin{proof}
It suffices to equate the coefficients of $t^r$ in
\[
 k(u,u+tz)=k(-tz,u+tz)=(-t)^r k(z,u+tz).\qedhere
\]
\end{proof}

\subsection{Lovelock's theorem at second order}

In \cite[Lemma~2.2]{NN} we used the first fundamental theorem of the
invariant theory of the orthogonal group to express the invariants as
linear combinations of total contractions. We give here a slightly
different proof, which consists in evaluating the derivatives on
squares. It applies equally well to oriented manifolds.

\begin{proposition}\label{p:two}
In every dimension and signature the tensors $L_j$ with $0\le2j<n$
form a basis of the natural symmetric divergence-free two-tensors of
order at most two, both with and without an orientation.
\end{proposition}
\begin{proof}
Let us fix $g_0$ and put $g_1=0$. By Lemma~\ref{l:degree} it suffices
to compute, at $g_2=0$, the polynomials
\[
 \Phi_j=D_2^j E[a_1^2\otimes b_1^2,\ldots,a_j^2\otimes b_j^2](u,u).
\]
Indeed, the squares of covectors span $\Sym^2V$ and, by
\eqref{eq:normal}, the values so obtained determine $E$ in any system
of coordinates.

By \eqref{eq:div}, we may add to $u$ any multiple of $b_i$ without
altering the value of the polynomial. We may likewise replace $a_i$ by
$a_i+t b_i$. In fact, the difference in the $i$th argument is
precisely the tensor occurring in \eqref{eq:shift} for $w=t a_i+t^2
b_i/2$, and it suffices to differentiate that identity with respect to
the remaining arguments.

It follows from Lemma~\ref{l:interchange} that the polynomial is
invariant under the transpositions $(u,b_i)$ and $(a_i,b_i)$ and hence
under any permutation of its $2j+1$ arguments. We may therefore add a
multiple of any one of them to any other. If they are linearly
dependent we can, in this way, make one of them zero. In particular,
$\Phi_j=0$ if $2j+1>n$.

Suppose $2j+1\le n$ and denote by $\operatorname{Gram}_j$ the Gram determinant
of the $2j+1$ covectors with respect to $g_0^{-1}$. On the open set
$\operatorname{Gram}_j\ne0$, the quotient $\Phi_j/\operatorname{Gram}_j$ is unchanged by
permutations and by adding a multiple of one covector to another.
It is also unchanged on multiplying one of them by a nonzero
scalar, since both numerator and denominator are quadratic in it.

Fix an orthonormal $(2j+1)$-frame and take a tuple sufficiently
near it. The leading Gram minors are nonzero. We may therefore
orthogonalize the tuple, subtracting from each covector its
projections on the preceding ones, and divide each resulting
covector by the square root of the absolute value of its square.
These are precisely operations of the kind just considered. The
orthonormal frame so obtained has the same sequence of signs as
the one we have fixed.

If $2j+1<n$, any two such frames are related by a proper isometry,
since we may adjust the determinant on the orthogonal complement. If
$2j+1=n$, we restrict ourselves to bases with the orientation of the
chosen frame. Gram--Schmidt orthogonalization with positive
normalizing factors preserves this orientation. In either case
naturality implies that the quotient is constant on a nonempty open
set. Thus
\[
 \Phi_j=c\,\det\big(g_0^{-1}(v_i,v_k)\big)_{0\le i,k\le 2j},
 \qquad (v_0,\ldots,v_{2j})=(u,a_1,b_1,\ldots,a_j,b_j).
\]
As this is a polynomial identity, it holds for arbitrary covectors.
Finally, $\GL^+(n)$ acts transitively on the metrics of a given
signature, as is seen by choosing oriented orthonormal bases. Since a
linear change of coordinates preserves the vanishing of the
derivatives of the metric, the constant $c$ is independent of $g_0$.
This argument includes the case $j=0$.

To finish the proof we need only exhibit the corresponding number of
linearly independent tensors. In \eqref{eq:lov}, transposing the
determinant and interchanging the two pairs of indices of each
curvature tensor proves the symmetry after lowering the first index.
On taking the divergence, the alternation in $a,i_\nu,k_\nu$ gives
zero in each summand by the differential Bianchi identity. Recall
that, for $g_1=0$, we have
\begin{equation}\label{eq:R}
 2R_{abcd}=g_{ad,bc}+g_{bc,ad}-g_{ac,bd}-g_{bd,ac}.
\end{equation}
The terms omitted in this formula are quadratic in $g_1$. Hence the
differential Bianchi identity follows here also from the commutativity
of partial derivatives.

For the metric $g(z)=(1-Kg_0(z,z)/2)g_0$ we have
$R^{pq}{}_{ik}=K\delta^{pq}_{ik}$ at the origin. The two permutations
in each curvature factor cancel $2^{-j}$. Expanding the determinant,
we see that contracting a pair in a generalized delta of length $d$
gives $n-d+1$ times the delta of length one less. Hence
\[
 (L_j)^a{}_b=\frac{(n-1)!}{(n-1-2j)!}K^j\delta^a_b .
\]
The linear independence follows on varying $K$.
\end{proof}

\section{The principal Helmholtz identity}\label{sec:skew}

In the proof of Proposition~\ref{p:two} the interchange of the pair of
indices of the tensor with the pair of indices of the metric left the
derivative unaltered. We shall see that, at third order, the same
interchange changes its sign.

We may suppose $n\ge2$, since for $n=1$ the assertion follows at once
from Lemma~\ref{l:degree}. Whether or not an orientation is given, the
symbol of order three of the linearization of $E$ at a jet of the
metric is the map
\[
 \sigma_E(p):\Sym^2 V\longrightarrow\Sym^2 V^*,\qquad
 \sigma_E(p)h=D_3E[h\otimes p^3].
\]
Write $h\ip T=h_{ab}T^{ab}$ for contraction. The highest Helmholtz
condition for $\mu_g E^{ab}$ is precisely \eqref{eq:skew} below.
Indeed, put both orders equal to three in \cite[p.~343,
(2.26)--(2.27)]{A84} and cancel the factor $\mu_g$, which has order
zero. See also the Helmholtz conditions in \cite[(2.20)]{AP}.

The identity is therefore a consequence of local variationality
\cite{AD} and the theorem of Anderson and Pohjanpelto
\cite[Theorem~1]{AP}. We shall prove it directly, using only
naturality and the vanishing of the divergence.

\begin{proposition}\label{l:skew}
For every metric three-jet, every $p\in V$ and all $h,k\in\Sym^2 V$,
\begin{equation}\label{eq:skew}
 k\ip\sigma_E(p)h=-h\ip\sigma_E(p)k .
\end{equation}
\end{proposition}
\begin{proof}
Put $T^{ab}=\mu_g E^{ab}$ and let $DT$ denote its linearization, which
takes symmetric covariant tensors into contravariant tensor densities.
Let $J=DT-(DT)^*$, where the formal adjoint is defined by the equality
$\int k\ip DT[h]=\int h\ip(DT)^*[k]$ for compactly supported tensors.

First of all, for any vector field $\xi$ with compact support, the
vanishing of the divergence gives $\int T\ip\Lie_\xi g=2\int
E^{ab}\nabla_a\xi_b\,\mu_g=0$. Differentiating with respect to the
metric in the direction of $h$, we obtain
\[
 \int DT[h]\ip\Lie_\xi g
 =-\int T\ip\Lie_\xi h
 =\int(\Lie_\xi T)\ip h
 =\int DT[\Lie_\xi g]\ip h .
\]
The second equality follows on integrating the Lie derivative of a
density with compact support. For the last one we differentiate the
naturality condition along the flow of the vector field, which
preserves the orientation. As $h$ is arbitrary, we conclude that
\begin{equation}\label{eq:J}
 J[\Lie_\xi g]=0
\end{equation}
at each point. We may thus choose $\xi$ in a neighbourhood of the
origin and multiply it by a function with compact support which is
identically one near the origin.

Write $J[h]=\sum_{d=0}^3J_d[\partial^d h]$. Three integrations by
parts give the negative transpose for the coefficient of order three
of the adjoint, since differentiating a coefficient gives a term of
lower order in $h$. Hence
\[
 J_3[h\otimes p^3]=\mu_g\big(\sigma_E(p)+\sigma_E(p)^{\mathsf t}\big)h .
\]
It suffices to prove that $J_3$ vanishes. The lower coefficients
$J_0,J_1,J_2$ are functions of the six-jet of $g$ (more precisely,
$J_d$ has order at most $6-d$). The coefficient $J_3$, however,
depends only on the three-jet and is polynomial of degree at most
$n-2$ in $g_3$ by Lemma~\ref{l:degree}.

Let us first suppose that $g_1=0$ and that $\iota_v g_3=0$ for some
nonzero vector $v$. We choose a vector field $\xi$ whose components
are quadratic polynomials near the origin and such that
\[
 \xi(0)=v,\qquad \partial_i\xi^a(0)=0,\qquad
 \xi^a{}_{,ij}(0)=-v^b\partial_b\Gamma^a_{ij}(0).
\]
With this choice the two-jet of $h=\Lie_\xi g$ at the origin is zero.
In fact, $h(0)=0$ and, on differentiating the equality
$g_{ij,k}=g_{aj}\Gamma^a_{ki}+g_{ia}\Gamma^a_{kj}$, we obtain at the
origin
\begin{align*}
 \partial_k h_{ij}
 &= v^b g_{ij,bk}+g_{aj}\xi^a{}_{,ik}+g_{ia}\xi^a{}_{,jk}\\
 &= v^b\big(g_{ij,bk}-g_{aj}\partial_b\Gamma^a_{ki}
                        -g_{ia}\partial_b\Gamma^a_{kj}\big)=0 .
\end{align*}
As for $\partial^2h$, all the summands except $\iota_v g_3$ contain
$g_1$, $\partial\xi$ or $\partial^3\xi$ and hence vanish as well.

We can now vary $g_4$ by $B$ without changing $\xi$, which depends
only on $g_0,g_2,v$. The terms of $J$ of order less than three in
\eqref{eq:J} still vanish, whatever their coefficients. In $\partial^3
h$ the only change is the term $\iota_v B$ arising from
$\xi^b\partial_b g_{ij}$. By subtraction we have $J_3[\iota_v B]=0$.
This proves the assertion in the case under consideration, since
contraction with $v$ is surjective. Indeed, $\iota_v(k\otimes
p^4)=p(v)k\otimes p^3$, and the tensors so obtained with $p(v)\ne0$
span the whole space, by continuity and polarization.

To pass to the general case, fix $g_0,g_2$ and let $B_i=h_i\otimes
p_i^3$ be $d$ tensors, $0\le d\le n-2$. There exists a vector $v\ne0$
in the common kernel of the $p_i$. Then
\[
 \iota_v\Big(\sum_{i=1}^d t_iB_i\Big)
       =\sum_{i=1}^d t_i p_i(v)\,h_i\otimes p_i^2=0.
\]
By what we have just proved, $J_3$ vanishes for
$g_3=\sum_{i=1}^d t_iB_i$, whatever the values of the parameters.
In particular, the coefficient of $t_1\cdots t_d$, namely
$D_3^dJ_3|_{g_3=0}[B_1,\ldots,B_d]$, is zero. For $d=0$ this is the
constant term.

By polarization, all the Taylor coefficients up to degree $n-2$
vanish. The bound on the degree proves \eqref{eq:skew} for $g_1=0$.
Finally, differentiating \eqref{eq:normal} with respect to $g_3$ gives
the result in arbitrary coordinates.
\end{proof}

\section{Reduction to a problem of invariant theory}\label{sec:leading}

\subsection{The highest nonzero derivative}

Let $m$ be the maximum degree of the polynomial $E(g_0,0,g_2,g_3)$ in
$g_3$ as $(g_0,g_2)$ varies (Lemma~\ref{l:degree}). We put $m=0$ if
$E$ is independent of $g_3$. By \eqref{eq:normal} the same bound holds
in any coordinates. If $m>0$, put
\[
 A(g_0,g_2)=D_3^m E(g_0,0,g_2,g_3).
\]
By \eqref{eq:normal}, $D_3^mE$ is independent of $g_3$ even for
$g_1\ne0$. Thus $A$ is the restriction to $g_1=0$ of a natural tensor
of order at most two and $D_2A$ is the restriction of the second
tensorial derivative of $D_3^mE$.

For $g_1=0$, the symmetry $z\mapsto-z$ fixes $g_2$, changes the sign
of $g_3$ and acts trivially on two-tensors. Thus $m$ is even if we
consider all local diffeomorphisms, and also in the oriented case when
$n$ is even. The next two lemmas do not require this observation.

To study the symmetries of $A$, fix $g_0,g_2$. For any covectors
$u_0,\ldots,u_m,p_1,\ldots,p_m\in V$, put
\begin{equation}\label{eq:P}
 P=A[u_1^2\otimes p_1^3,\ldots,u_m^2\otimes p_m^3](u_0,u_0),
 \qquad L=\Span(p_1,\ldots,p_m).
\end{equation}
As before, $P$ determines $A$ by polarization with respect to the
$u_i$ and the $p_i$.

\begin{lemma}\label{l:alt}
For every fixed pair $g_0,g_2$ and tuple of $p_i$, the polynomial
$P$ evaluates an alternating $(m+1)$-form on $\Sym^2(V/L)$ at the
classes $[u_0]^2,\ldots,[u_m]^2$. It is unchanged by
$p_i\mapsto p_i+t p_j$ for $i\ne j$.
\end{lemma}
\begin{proof}
For fixed $p_i$, the polynomial $P$ is the value of a multilinear
form in $m+1$ arguments at $u_0^2,\ldots,u_m^2$. Put $p=p_i$ in
\eqref{eq:skew} and differentiate $m-1$ times with respect to $g_3$ in
the remaining directions occurring in $A$. We may thus interchange
$u_0^2$ and $u_i^2$, keeping all the $p_i$ fixed, with a change of
sign. The form is alternating, since the transpositions $(0\,i)$
generate the symmetric group.

By \eqref{eq:div} the tensor annihilates each $p_i$ in its first
argument. Hence the kernel of the alternating form contains $L\cdot
V$, the span of the symmetric products with one factor in $L$. In a
basis adapted to $L$ one sees that $L\cdot V$ is precisely the kernel
of $\Sym^2V\to\Sym^2(V/L)$. This proves the first assertion.

To prove the second, make the substitution $p_i\mapsto p_i+t p_j$ in
$P$ and differentiate at $t=0$. The derivative is quadratic in $p_i$
and in each $u_r$. Since $L$ is unchanged, it is still invariant under
$u_r\mapsto u_r+t'p_i$. By Lemma~\ref{l:interchange} we may
interchange $p_i,u_r$ for any $r$. The derivative is thus both
symmetric and alternating in the $u$'s and hence zero. This argument
applies at every point of the line.

In particular, for linearly dependent $p_i$ these substitutions make
one of the covectors zero, so that $P=0$.
\end{proof}

If the $p_i$ are linearly independent, let us put
\[
             N_m=\dim\Sym^2(V/L)=\frac{(n-m)(n-m+1)}2 .
\]
Hence $m+1\le N_m$ if $A\ne0$. We shall need a more precise
inequality.

\subsection{Dependence on second derivatives}

\begin{lemma}\label{l:lower}
For $d\ge1$ the expression
\begin{equation}\label{eq:lower}
 D_2^dP[a_1^2\otimes b_1^2,\ldots,a_d^2\otimes b_d^2]
\end{equation}
vanishes whenever any $a_i$ or $b_i$ equals some $u_r$ modulo $L$.
In particular $A$ is polynomial in $g_2$ and
\begin{equation}\label{eq:bound}
           D_2^d A\ne0\quad\Longrightarrow\quad
           2d+m+1\le N_m \qquad(d\ge0).
\end{equation}
\end{lemma}
\begin{proof}
Put $g_1=g_4=0$ and $B=g_3$. In the coordinate frame $e_a$ the
vanishing of the divergence reads
\begin{equation}\label{eq:split}
 0=\sum_a\left\{D_1E^{ab}[\iota_{e_a}g_2]
                      +D_2E^{ab}[\iota_{e_a}B]\right\}.
\end{equation}
Here $D_1,D_2$ are partial derivatives in the chosen coordinates.
The derivative $D_3$ is intrinsic, but its contribution vanishes
since $g_4=0$. The Christoffel symbols and the term arising from
$g_0$ also vanish. To bound the degree in $B$ of the first summand write the
right hand side of \eqref{eq:normal} as
\[
 \sum_{\nu=0}^m\frac1{\nu!}A_\nu(g_0,g_2+F_2)
                      [B+F_3,\ldots,B+F_3].
\]
Differentiating in $g_1$, we either differentiate $A_\nu$ through
$F_2$, retaining the $\nu$ arguments, or replace one argument by
$D_1F_3$. Neither $F_i$ depends on $B$, so the first summand in
\eqref{eq:split} has degree at most $m$. Taking the terms of degree
$m+1$ in the second and multiplying by $m!$ gives
\[
 \sum_a (D_2A^{ab})[\iota_{e_a}B][B,\ldots,B]=0 .
\]

Let us polarize this identity. Put $B_0=x^2\otimes y^3$ and
$B_i=u_i^2\otimes p_i^3$ for $i>0$. Substituting $B=\sum_{i=0}^m
t_iB_i$, taking the coefficient of $t_0\cdots t_m$, dividing by $m!$
and contracting with $y$, we have
\[
 \sum_{i=0}^m\sum_{a,b} y_b (D_2 A^{ab})[\iota_{e_a}B_i]
       [B_0,\ldots,\widehat B_i,\ldots,B_m]=0 .
\]
For $i>0$ the last bracket contains $B_0$, so that contraction with
$y$ gives zero by differentiation of \eqref{eq:div}. For $i=0$, a
second contraction with $y$ comes from $\iota_{e_a}B_0=y_a x^2\otimes
y^2$. Hence $D_2P[x^2\otimes y^2]=0$ for $u_0=y$.

For fixed $p_i$, write $Q=D_2P[x^2\otimes y^2]$. Differentiating
\eqref{eq:shift} $m$ times with respect to $g_3$ gives invariance
under $x\mapsto x+t y$. Hence $Q$ is symmetric in $x,y$ by
Lemma~\ref{l:interchange}. We have therefore proved the successive
vanishings
\[
 \left.Q\right|_{u_0=y}=0
 \ \Longrightarrow\ \left.Q\right|_{u_0=x}=0
 \ \Longrightarrow\ Q=0\quad\text{if }[u_r]\in\{[x],[y]\}
                    \text{ in }V/L ,
\]
where the last implication follows from Lemma~\ref{l:alt} by
interchanging the slots $0,r$. Further differentiation in $g_2$
and symmetry of the higher differentials give the assertion about
\eqref{eq:lower}.

To prove the inequality, let $p_1,\ldots,p_m$ be linearly independent.
By Lemma~\ref{l:alt}, the expression \eqref{eq:lower} is the value of
an alternating $(m+1)$-form on $\Sym^2(V/L)$. We have just seen that
the kernel of this form contains the following $2d$ elements
\[
                 [a_1]^2,[b_1]^2,\ldots,[a_d]^2,[b_d]^2 .
\]
As squares span the symmetric square, these elements span a subspace
of dimension $\min(2d,N_m)$ for a dense open set of choices. If
$2d+m+1>N_m$, the quotient has dimension less than $m+1$ and the form
is zero. By continuity and polarization $D_2^d A=0$, proving
\eqref{eq:bound}. Taylor's formula shows that $A$ is polynomial in
$g_2$.
\end{proof}

\subsection{The spaces of invariants}

Fix $g_0$ and let $O$ be the orthogonal group of $(V,g_0^{-1})$. Put
$\mathcal G=O$ or $\mathcal G=\SO(V,g_0^{-1})$ according as we work
without or with an orientation.

Although $g_2\mapsto A(g_0,g_2)$ is $\mathcal G$-equivariant, its
value at an arbitrary $g_2$ need not be $\mathcal G$-invariant. Its
derivatives at the origin, however, are invariant and, by the
preceding lemma, determine the map.

For $d\ge0$, $m\ge1$, let us associate with each tensor
\[
 C\in\Sym^2 V^*\otimes\Sym^d(U_2^*)\otimes\Sym^m(U_3^*)
\]
the polynomial
\begin{equation}\label{eq:psi}
 \Psi_C=C\big[(a_i^2\otimes b_i^2)_{i=1}^d\,;\,
              (u_j^2\otimes p_j^3)_{j=1}^m\big](u_0,u_0).
\end{equation}
The first list is empty if $d=0$. Polarization recovers $C$ from
$\Psi_C$. Observe that the symmetry in the $m$ arguments of $U_3$
amounts to invariance of $\Psi_C$ under simultaneous permutation
of the pairs $(u_j,p_j)$, $1\le j\le m$.

\begin{definition}\label{d:div}
We denote by $\Div^{d,m}$ the subspace of these tensors $C$ for
which $\Psi_C$ has the following properties, with
$L=\Span(p_1,\ldots,p_m)$.
\begin{enumerate}
\setlength{\itemsep}{1pt}
\item As a function of $u_0,\ldots,u_m$ it is the value of an
alternating form on $\Sym^2(V/L)$ at $[u_0]^2,\ldots,[u_m]^2$.
\item It is unchanged by replacing $p_i$ by $p_i+t p_j$ for $i\ne j$.
\item It vanishes if any $a_i$ or $b_i$ coincides with any $u_j$
modulo $L$.
\item It is unchanged by replacing $a_i$ by $a_i+t b_i$ for any $i$.
\end{enumerate}
\end{definition}

These conditions are linear in $C$ and are preserved by linear changes
of basis. As in the proof of Lemma~\ref{l:lower}, the space so defined
is zero if $m<n$ and $2d+m+1>N_m$. For $m\ge n$ it is also zero, since
$L=V$ for a dense open set of choices.

In either category let $\mathcal T_m$ denote the space of natural
symmetric and divergence-free two-tensors of order at most three and
degree at most $m$ in $g_3$. Thus $\mathcal T_0$ is the space of
Proposition~\ref{p:two}.

\begin{proposition}\label{p:inclusion}
For $m\ge1$ the map
\[
 E\longmapsto \big(D_2^dD_3^mE(g_0,0,0,0)\big)_{d\ge0}
\]
induces an inclusion of vector spaces
\[
 \mathcal T_m/\mathcal T_{m-1}
       \lhook\joinrel\longrightarrow
        \bigoplus_{d\ge0}(\Div^{d,m})^{\mathcal G} .
\]
\end{proposition}
\begin{proof}
The map clearly vanishes on $\mathcal T_{m-1}$. For tensors of degree
exactly $m$, Lemmas~\ref{l:alt} and~\ref{l:lower} give the first
three conditions of Definition~\ref{d:div}. For the fourth one, when $d\ge1$, it
suffices to differentiate \eqref{eq:shift} $m$ times in $g_3$ and
$d-1$ times in $g_2$, taking $w=t a_i+t^2 b_i/2$ as in the proof
of Proposition~\ref{p:two}. As the jet $(g_0,0,0,0)$ is fixed by
$\mathcal G$, invariance follows from naturality.

Conversely, if all the derivatives in the statement are zero, Taylor's
formula gives $A(g_0,g_2)=0$ for any $g_2$. By orientation-preserving
linear changes of coordinates we may vary $g_0$ and, by
\eqref{eq:normal}, we conclude that $D_3^mE=0$ at every jet. Hence
$E\in\mathcal T_{m-1}$.
\end{proof}

This is the analogue of \cite[Theorem~1.11]{NN}. By \eqref{eq:bound}
only finitely many summands can be nonzero. Observe that we have
proved an inclusion. We do not know, in general, which invariants
are the derivatives of a natural divergence-free tensor.

\subsection{The case of dimension at most four}

If we consider all local diffeomorphisms, the preceding results
already suffice to prove Theorem~\ref{th:n} in low dimensions.

\begin{corollary}\label{c:low}
In dimension four the symmetric divergence-free two-tensors of
order at most three which are natural with respect to all local
diffeomorphisms are precisely
\[
                            a\,g+b\,G,\qquad a,b\in\R .
\]
The same holds in dimension three. In dimensions one and two we
obtain only the multiples of the metric.
\end{corollary}
\begin{proof}
Suppose $m>0$. By symmetry with respect to the origin $m$ is even
and, by Lemma~\ref{l:degree}, $m<n$. This leaves only $m=2$, in
dimensions three and four. In dimension three $N_2=1<3$, whereas
in dimension four $N_2=3$. Hence \eqref{eq:bound} leaves only
$d=0$, $m=2$, $n=4$.

Let $C\in(\Div^{0,2})^O$. On a dense open set we may make $p_1,p_2$
orthogonal by subtracting a multiple of $p_1$ from $p_2$. We may
also take $u_0,u_1,u_2$ in $L^\perp$, by Definition~\ref{d:div}.
Reflection in $p_1^\perp$ leaves all these covectors fixed except
$p_1$, which it changes into $-p_1$. As $\Psi_C$ is cubic in $p_1$,
we obtain $\Psi_C=-\Psi_C$. Hence $C=0$.

By Proposition~\ref{p:inclusion} this contradicts the assumption
$m>0$. We conclude by Proposition~\ref{p:two}.
\end{proof}

We shall now see what happens in dimension four when the reflection
used in the proof is no longer allowed. We return to the general
case in Section~\ref{sec:general}.

\section{The oriented four-dimensional case}\label{sec:four}

Let us first determine, up to a constant factor, the second derivative
of $E$ with respect to the third derivatives of the metric. To prove
Theorem~\ref{th:4} it will then suffice to check that, for Lovelock's
tensor $H$, this derivative is not zero.

\subsection{The invariant of degree two}

For covectors $a,b,c,d$, put $\eps(a,b,c,d)\vol_g=a\wedge b\wedge
c\wedge d$. Thus $\eps$ is the alternating function defined by the
inverse volume element on $a,b,c,d$ and depends only on $g_0$ and the
orientation.

\begin{proposition}\label{p:upper}
In dimension four the only nonzero space
$(\Div^{d,m})^{\SO(V,g_0^{-1})}$ with $m>0$ is obtained for
$d=0$, $m=2$. It has dimension one. In the notation of
\eqref{eq:psi}, a generator is given by
\begin{equation}\label{eq:delta}
 \Delta=\prod_{i=0}^2\eps(p,q,u_i,u_{i+1}),\qquad
 p=p_1,\quad q=p_2,\quad u_3=u_0 .
\end{equation}
\end{proposition}
\begin{proof}
Let $C$ be a nonzero invariant. The symmetry with respect to the
origin preserves orientation and multiplies $\Psi_C$ by $(-1)^m$.
Hence $m$ is even. By the observation following
Definition~\ref{d:div}, we have $m<4$ and $2d+m+1\le N_m$. Thus
$m=2$ and, since $N_2=3$, $d=0$.

For linearly independent $p,q$, the polynomial $\Psi_C$ gives an
alternating form of maximum degree on the three-dimensional space
$\Sym^2(V/L)$. The product $\Delta$ is quadratic in each $[u_i]$ and
changes sign on interchanging any two of them. Moreover, its value on
$(e,f,e+f)$ is nonzero for any basis $e,f$ of $V/L$. Thus it generates
the space of forms of maximum degree.

The coefficient of proportionality between $\Psi_C$ and $\Delta$
depends only on the plane $L$. Indeed, both are unchanged on adding a
multiple of $p$ to $q$ or conversely, and both are cubic in each
of $p,q$. These substitutions and multiplication of either covector
by a nonzero scalar generate all changes of basis of $L$.

By completing orthonormal bases we see that the proper isometries act
transitively on the nondegenerate planes of any fixed admissible
signature. The coefficient is therefore constant on a nonempty open
set of pairs and the polynomial identity extends to all pairs.

Conversely, $\Delta$ is invariant under proper isometries.
Interchanging $(u_1,p)$ and $(u_2,q)$ gives two changes of sign, so
its polarization is symmetric in the two factors $U_3$. The first
two conditions of Definition~\ref{d:div} are clear from
\eqref{eq:delta} and the remaining ones are void.
\end{proof}

It follows from Proposition~\ref{p:inclusion} that any tensor $E$ as
in Theorem~\ref{th:4} is of degree at most two in $g_3$ and that
\[
  D_3^2E[u_1^2\otimes p^3,u_2^2\otimes q^3](u_0,u_0)
                         =\gamma_E\Delta
\]
for $g_1=0$. By \eqref{eq:bound} the coefficient is independent of
$g_2$ and, by oriented linear changes of coordinates, $\gamma_E$ is
the same for all $g_0$ of the given signature. It remains to exhibit a
tensor for which $\gamma_E\ne0$.

\subsection{The cubic and its normalization}

We denote by $\epsilon_{abcd}$ the components of $\vol_g$ and raise
the indices with $g$. Thus $\epsilon^{abcd}p_a q_b u_c
v_d=s\,\eps(p,q,u,v)$, where $s=(-1)^{n_-}$ and $n_-$ is the number of
negative signs in the signature.

For two-forms we put $\langle F,B\rangle=\tfrac12 F_{ab}B^{ab}$ and
$F\wedge\star B=\langle F,B\rangle\vol_g$. Computing in an orthonormal
frame we have $\star^2=s\,\mathrm{id}$ and hence
\begin{equation}\label{eq:star}
 \langle F,\star B\rangle\vol_g
 = F\wedge\star^2 B=s\,F\wedge B .
\end{equation}
Thus $\star$ is self-adjoint and is real even in Lorentzian signature,
where $s=-1$. In local coordinates \eqref{eq:var} reads
\begin{equation}\label{eq:indices}
 U_{ab}{}^{cd}=\tfrac12\epsilon_{ab}{}^{ef}R_{ef}{}^{cd},\qquad
 \cC=\tfrac18 U_{ab}{}^{cd}U_{cd}{}^{ef}U_{ef}{}^{ab}.
\end{equation}
Each summation over ordered pairs of indices introduces a factor $1/2$
in the trace.

To compare this invariant with the cubic considered by Lovelock
\cite{L69}, we take the expression given in
\cite[eqs.~(2.8)--(2.9)]{CNCL}. With our conventions for the curvature
and the volume form, the dual used there is
$\widehat U^{ab}{}_{cd}=\epsilon^{abef}R_{efcd}=2U^{ab}{}_{cd}$.
Thus the corresponding Lagrangian density is
\[
 \big(\widehat U^{ab}{}_{cd}\widehat U^{cd}{}_{ef}
      \widehat U^{ef}{}_{ab}\big)\mu_g=64\,\cC\,\mu_g .
\]
One factor $2^3$ comes from the duals and the other $2^3$ from the
trace. The constant and the scalar curvature give the two Euler
tensors of lower order, up to constant factors, whereas the Euler and
Pontryagin densities have zero Euler tensor.

\subsection{An explicit tensor of order at most three}

We shall now compute the Euler tensor $H$ of this cubic. Let
$\Pcal^{abcd}\delta R_{abcd}$ be the variation of $\cC$ with respect
to the curvature, the metric $g$ being fixed. By the cyclic property
of the trace in \eqref{eq:indices}, we have
\begin{equation}\label{eq:curvder}
 \Pcal^{abcd}=\tfrac{3}{16}
       U^{ab}{}_{ef}U^{ef}{}_{gh}\epsilon^{ghcd}.
\end{equation}
The self-adjointness of $\star\cR\star\cR\star$ implies skew-symmetry
in each pair of indices and symmetry under interchange of the pairs.
Put $Q_{ab}=\Pcal_a{}^{cde}R_{bcde}$ and denote by $\Sym_{ab}$ the
average over the two permutations of $a,b$.

If $h=\delta g$, the variation of $\cC$ with respect to the metric,
keeping $R_{abcd}$ fixed, is $-2Q^{ab}h_{ab}$. Indeed, let us pull
back both the metric and the covariant curvature tensor by $I+t
h^\sharp/2$, where $(h^\sharp)^a{}_b=g^{ac}h_{cb}$. The scalar is
unchanged, the variation of the metric is $h$ and, by the symmetries
just mentioned, each of the four indices of the curvature tensor
contributes $\tfrac12 Q^{ab}h_{ab}$.

When the curvature varies with the metric, we have
\begin{align*}
 \delta R_{abcd}
 &= h_{ae}R^e{}_{bcd}
    +g_{ae}(\nabla_c\delta\Gamma^e_{db}-\nabla_d\delta\Gamma^e_{cb}),\\
 g_{ae}\delta\Gamma^e_{db}
 &=\tfrac12(\nabla_d h_{ab}+\nabla_b h_{ad}-\nabla_a h_{db}).
\end{align*}
On contracting, the term containing the symmetric tensor $h_{ab}$
disappears and the other two give $\Pcal^{abcd}\delta
R_{abcd}=Q^{ab}h_{ab} +2\Pcal^{abcd}\nabla_c\nabla_bh_{ad}$. Taking
into account the variation of the density and integrating twice by
parts, we obtain
\begin{equation}\label{eq:explicit}
 H_{ab}=\Sym_{ab}\big(Q_{ab}-2\nabla^c\nabla^d\Pcal_{acdb}\big)
                         -\tfrac12\cC g_{ab}.
\end{equation}
This tensor is natural, symmetric and changes sign on reversing the
orientation. Varying the metric by a flow with compact support gives
$\int H^{ab}\nabla_a\xi_b\,\mu_g=0$, whence $\nabla_a H^{ab}=0$.

It remains to see why the fourth derivatives of the metric disappear
from this expression. The differential Bianchi identity, applied to
each of the two pairs of curvature indices, gives
\[
 \nabla^c U_{ac}{}^{ef}=0,\qquad
 \epsilon_{ghdb}\nabla^d U_{ef}{}^{gh}=0 .
\]
In the inner differentiation of \eqref{eq:curvder}, the second
equality eliminates the derivative of the second factor. Commuting
$\nabla^c$ and $\nabla^d$ on the first factor and using the first
equality, we obtain
\begin{equation}\label{eq:manifest}
\begin{split}
 \nabla^c\nabla^d\Pcal_{acdb}
 =\tfrac{3}{16}\epsilon_{ghdb}\big(&
 ([\nabla^c,\nabla^d]U_{ac}{}^{ef})U_{ef}{}^{gh}\\
 &+(\nabla^d U_{ac}{}^{ef})(\nabla^c U_{ef}{}^{gh})\big).
\end{split}
\end{equation}
Since the commutator acts by the curvature on each index, the terms of
$H$ are either cubic in the curvature or quadratic in its first
covariant derivative.

\subsection{The coefficient of the third derivatives}

To determine $\gamma_H$ it suffices to put $g_1=g_2=0$. Let
$B_i=u_i^2\otimes p_i^3$, $w_i=p_i\wedge u_i$ and $v_i=\star w_i$,
for $i=1,2$. By \eqref{eq:R},
\[
 D_2R_{acef}[u_i^2\otimes p_i^2]=-\tfrac12(w_i)_{ac}(w_i)_{ef}.
\]
As the volume form is parallel and the third derivatives of the
metric occur only on differentiating $g_2$, we have
\begin{align*}
 D_3(\nabla_d U_{ac}{}^{ef})[B_i]
  &=\tfrac12(p_i)_d\epsilon_{ac}{}^{kl}
                       D_2R_{kl}{}^{ef}[u_i^2\otimes p_i^2]\\
  &=-\tfrac14(p_i)_d\epsilon_{ac}{}^{kl}(w_i)_{kl}w_i^{ef}
   =-\tfrac12(p_i)_d(v_i)_{ac}w_i^{ef}.
\end{align*}
Only the last product in \eqref{eq:manifest} contributes to $D_3^2H$.
Let us substitute $B_1$ in the first factor and $B_2$ in the second
and contract the resulting contravariant tensor with $u_0^2$. The
corresponding summand in $D_3^2H[B_1,B_2](u_0,u_0)$ is
\begin{align*}
 &-\tfrac{3}{32}u_0^a u_0^b q^c p^d(v_1)_{ac}w_1^{ef}
                         (v_2)_{ef}\epsilon_{ghdb}w_2^{gh}\\
 &\qquad=-\tfrac38
 \langle u_0\wedge q,v_1\rangle\,
 \langle w_1,v_2\rangle\,
 \langle p\wedge u_0,v_2\rangle .
\end{align*}
Indeed, $w_1^{ef}(v_2)_{ef}=2\langle w_1,v_2\rangle$ and
$\epsilon_{ghdb}w_2^{gh}=2(v_2)_{db}$. If we put
$[ij]=\eps(p,q,u_i,u_j)$, the three scalar products are, by
\eqref{eq:star}, $-s[01],-s[12],s[20]$, respectively. Interchanging
the two arguments gives the same product. We conclude that
\begin{equation}\label{eq:gamma}
 D_3^2H[B_1,B_2](u_0,u_0)=-\tfrac{3s}{4}\Delta,\qquad
 \gamma_H=-\tfrac{3s}{4}\ne0
\end{equation}
for any signature. Indeed, in an oriented orthonormal coframe take
$p=e^1$, $q=e^2$, $u_1=e^3$, $u_2=e^4$ and $u_0=u_1+u_2$.
Then $\Delta=1$.

\begin{proof}[Proof of Theorem~\ref{th:4}]
By Propositions~\ref{p:inclusion} and~\ref{p:upper} and formula
\eqref{eq:gamma}, the quadratic part of $E-(\gamma_E/\gamma_H)H$ in
$g_3$ vanishes for $g_1=0$. The linear part vanishes by symmetry with
respect to the origin. Hence, by \eqref{eq:normal} and
Proposition~\ref{p:two}, the difference is a unique linear combination
of $g,G$. Conversely, all three tensors satisfy the hypotheses.
\end{proof}

\section{Invariants of the orthogonal group}\label{sec:general}

We shall now compute the spaces $(\Div^{d,m})^O$. The essential
point in this computation is a lemma on orthogonal invariants
which can be stated independently of the theory of natural tensors.

\subsection{A vanishing lemma}

\begin{lemma}[Vanishing of orthogonal invariants]\label{l:orth}
Let $W$ be a nondegenerate finite-dimensional real quadratic space
and let
\[
             F(u_1,\ldots,u_\ell,y,z_1,\ldots,z_b)
\]
be an $O(W)$-invariant polynomial, $\ell\ge2$, $b\ge0$. Assume the
following conditions.
\begin{enumerate}
\setlength{\itemsep}{1pt}
\item $F$ is homogeneous of degree two in each $u_i$, one in $y$,
and one or two in each $z_j$.
\item $F$ changes sign on interchanging any two of the $u_i$.
\item $F$ vanishes when $y=u_i$ for any $i$, and when $z_j=u_i$
for any $i$ and $j$.
\end{enumerate}
Then $F=0$.
\end{lemma}

\begin{remark}
Applying $-\mathrm{id}\in O(W)$, we see that the only case to be
considered is that in which the number of $z_j$ of degree one is
odd. Indeed, the total degree has to be even and $y$ contributes
one to this degree.

The bound $\ell\ge2$ is sharp. For $\ell=1$ the polynomial
\[
 F(u,y,z)=\langle u,u\rangle\langle y,z\rangle
             -\langle u,y\rangle\langle u,z\rangle
\]
on the Euclidean plane satisfies (1)--(3) and $F(e_1,e_2,e_2)=1$.

On the other hand, consider on oriented Euclidean three-space the
polynomial
\[
 F(u_1,u_2,y)=\langle u_1,u_2\rangle\,\vol(u_1,u_2,y).
\]
It satisfies (1)--(3) for $\ell=2$, $b=0$, and $F(e_1,e_1+e_2,e_3)=1$
in a positively oriented orthonormal basis. This polynomial is
invariant under $\SO(3)$ and changes sign under a reflection.
\end{remark}

Let us recall an elementary observation concerning alternating
forms depending on parameters. Invariance will always refer to the
simultaneous action on all the vectors, including the parameters.

\begin{lemma}\label{l:testing}
Let $\alpha(x_1,\ldots,x_q;z_1,\ldots,z_b)$ be an $O(W)$-invariant
polynomial which is multilinear and alternating in $x_1,\ldots,x_q$,
$q\ge1$. It is determined by the polynomials
\[
       \alpha(z_{j_1},\ldots,z_{j_q};z_1,\ldots,z_b)
       \qquad (j_1,\ldots,j_q\ \text{distinct}).
\]
In particular, $\alpha=0$ if $q>b$.
\end{lemma}
\begin{proof}
Suppose all these polynomials vanish. We may assume that the
parameters span a nondegenerate subspace, since this holds on a
dense open set. Indeed, it suffices that the Gram determinant of
the first $\min(b,\dim W)$ parameters be nonzero.

Complete an orthogonal basis of this subspace to an orthogonal
basis of $W$. A component of the form involving any one of the
added basis vectors is zero. For, if this vector occurs just once,
reflection in its orthogonal hyperplane fixes the parameters and
changes the sign of the component. If it occurs twice, we use
alternation. The remaining components vanish by multilinearity
and our assumption. This proves the lemma, including the case
of a linear form.
\end{proof}

We shall use the following notation. If $Z=(z_1,\ldots,z_b)$ and
$J=(j_1,\ldots,j_r)$ is an ordered family of distinct indices, put
$Z_J=(z_{j_1},\ldots,z_{j_r})$. We call the vectors of $Z_J$ the
selected parameters.

\begin{lemma}\label{l:aux}
Let $K(e,X,Z)$ be an $O(W)$-invariant polynomial, homogeneous of
degree three in $e$, multilinear and alternating in
$X=(x_1,\ldots,x_r)$, $r\ge2$, and homogeneous of degree two in
each of the parameters $Z=(z_1,\ldots,z_b)$. Suppose that $K$
vanishes whenever one of the $x_i$ is equal to $e$.

For every $J$ as above, assume that the polynomial
\[
        K(e,Z_J,Z)=K(e,(z_{j_1},\ldots,z_{j_r}),(z_1,\ldots,z_b))
\]
has the following properties.
\begin{enumerate}
\setlength{\itemsep}{1pt}
\item It is unchanged on adding a multiple of any one of the
vectors of $(e,Z_J)$ to any other. A selected parameter is changed
in both places in which it occurs.
\item It vanishes if any unselected parameter belongs to
$\Span(e,Z_J)$.
\end{enumerate}
Then $K=0$.
\end{lemma}
\begin{proof}
We proceed by induction on $b$, for all quadratic spaces and all
$r\ge2$ simultaneously. By Lemma~\ref{l:testing}, applied with
parameters $e,Z$, we need only compute the values $K(e,Z_J,Z)$,
since putting $e$ in any of the alternating arguments gives zero.
This settles the case $b<r$.

\smallskip
\noindent\emph{The coefficients of the polynomial.}
The case $W=0$ being trivial, fix a non-null vector $e$ and put
$W'=e^\perp$. We may take the
arguments of $X$ in $W'$, since their components along $e$ make no
contribution. Write
\[
                 z_j=w_j+t_j e,\qquad w_j\in W'.
\]
We first show that the coefficient of $t_j^2$ is zero. By
homogeneity, this coefficient is obtained by putting $z_j=e$.
For fixed values of the other $t_i$ it is an $O(W')$-invariant
alternating form in $X$ with the remaining $w_i$ as parameters.
By Lemma~\ref{l:testing} it suffices to evaluate it on these $w_i$.
In the alternating arguments we may replace each $w_i$ by $z_i$.
Condition (2) now applies, since the unselected parameter $z_j$
is equal to $e$.

Consequently, denoting $w=(w_1,\ldots,w_b)$, we have
\[
 K(e,X,Z)=\sum_{I\subseteq\{1,\ldots,b\}}
             \Big(\prod_{i\in I}t_i\Big) K_I(X,w).
\]
Here $e$ is fixed. Each $K_I$ is invariant under $O(W')$, linear
in the $w_i$ with $i\in I$ and quadratic in the remaining $w_j$.

Reflection in $W'$ changes $e$ into $-e$ and each $z_j$ into
$w_j-t_j e$. As $K$ is cubic in its first argument, $K_I=0$
for $|I|$ even. We may therefore suppose that $|I|$ is odd.

\smallskip
\noindent\emph{Alternation.}
We claim that $K_I$ is alternating in the $x_a$ and the $w_i$,
$i\in I$, taken together. Put $x_1=w_i$ for some $i\in I$.
By Lemma~\ref{l:testing}, applied to the remaining $r-1$ arguments
with parameters $w_1,\ldots,w_b$, it suffices to take
$x_2,\ldots,x_r$ among the $w_j$. The labels may be assumed
distinct and different from $i$, by alternation in $X$.

To compute this value of $K_I$, make the same substitutions in $K$
before taking the coefficient. In $X$ we may replace each chosen
$w_j$ by $z_j$, including $w_i$ by $z_i$. Condition (1) allows us
to subtract $t_i e$ from $z_i$ in both places where it occurs.
The resulting expression is independent of $t_i$. Its coefficient
of $\prod_{j\in I}t_j$ is therefore zero.

By multilinearity, $K_I$ changes sign under the transposition
$(x_1\,w_i)$ for every $i\in I$. Together with the permutations of
$X$ these transpositions generate all the required permutations.

\smallskip
\noindent\emph{The two conditions on the coefficients.}
Put $q=r+|I|$ and $I^c=\{1,\ldots,b\}\setminus I$. In view of the
preceding observation we may write
\[
      K_I(X,w)=\alpha_I\big((X,(w_i)_{i\in I}),(w_j)_{j\in I^c}\big),
\]
where the indices in each family are taken in increasing order.
The form $\alpha_I$ has $q$ alternating arguments and $|I^c|$ quadratic
parameters. If $|I^c|<q$, Lemma~\ref{l:testing} gives $\alpha_I=0$.

Otherwise choose $q$ distinct indices in $I^c$ and evaluate the form
on the corresponding parameters. We shall prove (1) and (2) for
this evaluation, with the $q$ selected vectors in place of
$(e,Z_J)$. By alternation we may place any two of them in the first
two positions, since $r\ge2$. Denote the indices thus ordered by
$j_1,\ldots,j_q$, and put $J=(j_1,\ldots,j_r)$.

Write $I=\{i_1<\cdots<i_{q-r}\}$. The evaluation in question is
the coefficient of $\prod_{i\in I}t_i$ in $K(e,Z_J,Z)$, where
\[
 z_j=w_j\quad(j\in I^c),\qquad
 z_{i_a}=w_{j_{r+a}}+t_{i_a}e\quad(1\le a\le q-r).
\]
Adding a multiple of $w_{j_1}$ to $w_{j_2}$ leaves all the $z_{i_a}$
fixed. By (1) the polynomial is unchanged, and so is the coefficient.

Similarly, if $k\in I^c$ is unselected and
$w_k\in\Span(w_{j_1},w_{j_2})$, the polynomial vanishes by (2),
and so does the coefficient. We may do this for any two selected
vectors. As the evaluation is quadratic in $w_k$, its polar form
vanishes on every pair of selected vectors and hence on their
span. This proves (2).

\smallskip
\noindent\emph{Conclusion of the induction.}
Choose any $k\in I^c$ and put $w_k=e'$. Denote the remaining
parameters by $Z''=(w_j)_{j\in I^c\setminus\{k\}}$. On $W'$ consider
the polynomial
\[
 K'(e',X'',Z'')=
       \alpha_I\big((e',X''),(w_j)_{j\in I^c}\big),\qquad w_k=e'.
\]
It is cubic in $e'$, since this vector occurs once as an argument
of the form and once as a quadratic parameter. It is alternating
in the $q-1=r+|I|-1\ge r$ arguments of $X''$ and vanishes if any
of them equals $e'$. It has $b-|I|-1$ quadratic parameters.

Selecting the arguments of $X''$ from $Z''$ amounts to selecting
$q$ parameters for $\alpha_I$, with $w_k$ in the first position.
Conditions (1) and (2) for $K'$ are precisely the two conditions
we have just proved for this selection. Hence $K'=0$ by induction.
As $k$ was arbitrary, every selection for $\alpha_I$ gives zero and
Lemma~\ref{l:testing} implies $\alpha_I=0$. This proves the vanishing
of all the coefficients. Finally $e$ was any non-null vector, so
the assertion follows by polynomiality.
\end{proof}

\begin{proof}[Proof of Lemma~\ref{l:orth}]
Put $u=u_1$, $v=u_2$ and regard $u_3,\ldots,u_\ell$ as additional
quadratic parameters. By alternation they satisfy the same vanishing
conditions as the other parameters. Denote by $Z$ the family of
all quadratic parameters apart from $u,v$, and by $Y$ the family
of linear arguments, including $y$.

Let us first see that $F$ is alternating in the arguments of $Y$.
Each of them gives zero on $\Span(u,v)$. On making two of them
equal, we obtain a polynomial quadratic in their common value
and invariant under the addition of either $u$ or $v$ to this
value. By Lemma~\ref{l:interchange} we may interchange the common
argument with either of these vectors. Thus the polynomial is
symmetric in $u,v$ and, being also skew-symmetric, it vanishes.

For fixed $Y,Z$ we can write $F=\beta(u^2,v^2)$, where $\beta$ is
an alternating bilinear form on $\Sym^2 W$. To apply the preceding
lemma we shall replace these two quadratic arguments by a cubic
and a linear one. Put
\[
 \begin{split}
 K(u,(w,Y),Z)
    &=\left.\frac{\dd}{\dd t}\right|_{t=0}F(u,u+t w,Y,Z)\\
    &=2\beta(u^2,u\odot w),\qquad
       u\odot w=\tfrac12(u\otimes w+w\otimes u).
 \end{split}
\]
If $w$ coincides with any vector of $Y$, this vector belongs to
$\Span(u,u+t w)$ for $t\ne0$, so that the polynomial being
differentiated vanishes identically. Thus $K$ is alternating in
$(w,Y)$ and vanishes when any of these arguments is equal to $u$.

Choose the alternating arguments among the parameters of $Z$, with
distinct labels. The resulting polynomial is cubic in $u$ and in
each selected parameter. By alternation we may put any one of the
selected vectors, say $z_i$, in the place of $w$. The vanishing
hypothesis on $F$ gives $\beta(z_i^2,v^2)=0$ for every $v$, whence
$\beta(z_i^2,\cdot)=0$ by polarization. Consequently
\[
 \beta\big((u+t z_i)^2,(u+t z_i)\odot z_i\big)
           =\beta(u^2,u\odot z_i),
\]
since the only other term not involving $z_i^2$ is a multiple of
$\beta(u\odot z_i,u\odot z_i)=0$.

The evaluation of $K$ is therefore invariant under $u\mapsto u+t z_i$.
Applying Lemma~\ref{l:interchange} in degree three, we see that it
changes sign on interchanging $u$ and $z_i$, the latter taken in
both its occurrences. These interchanges generate all permutations
of $u$ and the selected vectors. Conjugating the preceding addition
by such a permutation gives the addition of a multiple of any of
these vectors to any other, since the two signs cancel. This proves
condition (1) of Lemma~\ref{l:aux}.

If these vectors are linearly dependent we may make one of them
zero by the preceding operations. Otherwise, suppose that an
unselected $z_j\ne0$ belongs to their span. By interchanges,
multiplication by a nonzero scalar and additions, we may put
$z_j$ in the place of $u$. These operations multiply the evaluation
by a nonzero factor. The resulting value is zero since
$\beta(z_j^2,\cdot)=0$. This proves (2), the case $z_j=0$ being
immediate.

As $Y$ contains $y$, there are at least two alternating arguments
in $(w,Y)$. Lemma~\ref{l:aux} now gives $K=0$. To recover $F$, put
$u+t v$ in the place of $u$ and $u$ in the place of $w$. The
coefficient of $t^2$ in $2\beta((u+t v)^2,(u+t v)\odot u)$ is
$2\beta(v^2,u^2)=-2F$, proving the lemma.
\end{proof}

\subsection{Computation of the invariants}

In \eqref{eq:psi} we already have the alternation in $u_0,\ldots,u_m$
required by Lemma~\ref{l:orth}. To obtain the linear argument $y$ of
that lemma we shall use the reflection in each of the hyperplanes $p_i^\perp$.

\begin{proposition}\label{p:vanishing}
For every nondegenerate real quadratic space $V$ and all $d\ge0$,
$m\ge1$, one has
\[
                       (\Div^{d,m})^O=0 .
\]
\end{proposition}

\begin{proof}
Suppose, on the contrary, that $0\ne C\in(\Div^{d,m})^O$ and put
$\Psi=\Psi_C$. We may assume $m<n$ by the observation following
Definition~\ref{d:div}. Choose values of the arguments for which
$\Psi\ne0$ and all the leading Gram minors of $p_1,\ldots,p_m$ are
nonzero. This is possible since the latter condition defines a
dense open set.

By conditions (1) and (2) of Definition~\ref{d:div} we may
orthogonalize the $p_i$, without normalizing them, and project the
$u_k$ onto $W=L^\perp$, leaving the value of $\Psi$ unaltered. Fix the
mutually orthogonal non-null covectors $p_i$ so obtained. The subgroup
of $O$ fixing each of them induces on $W$ the whole orthogonal group
$O(W)$.

Let $x_1,\ldots,x_{2d}$ denote, in this order, the covectors
$a_1,b_1,\ldots,a_d,b_d$. If $\tau=(t_{ri})$ is a real $2d$ by $m$
matrix of independent parameters, put
\[
 x_r=z_r+\lambda_r,\qquad z_r\in W,\qquad
 \lambda_r=\sum_{i=1}^{m}t_{ri}p_i .
\]
Let $\Psi_\tau$ denote the resulting polynomial in the $t_{ri}$, with
coefficients depending on the $u_k,z_r$. For any $r$ and any $k$,
the remaining arguments being arbitrary, we have
\[
 \Psi(\ldots,\lambda_r+s u_k,\ldots)
 =s^2\Psi(\ldots,\lambda_r/s+u_k,\ldots)=0
 \qquad(s\ne0)
\]
by homogeneity and condition (3) of Definition~\ref{d:div}. For
$s=0$ the left hand side still vanishes. Hence there are no terms
of degree two in the entries of row $r$. Taking $s=1$ we see that
every coefficient of $\Psi_\tau$ vanishes when $z_r=u_k$. Moreover, each
nonzero coefficient is linear in $z_r$ if the corresponding monomial
contains an entry of row $r$, and quadratic in $z_r$ otherwise.

Let $\tau^{(i)}$ be obtained by changing the sign of the $i$th
column of $\tau$. Reflection in $p_i^\perp$ fixes $W$ pointwise and
leaves the other $p_j$ unchanged. It replaces $\tau$ by $\tau^{(i)}$
in the expressions for the $x_r$ and changes the sign of the factor
$p_i^3$ in \eqref{eq:psi}. By invariance,
\begin{equation}\label{eq:reflection}
             \Psi_\tau=-\Psi_{\tau^{(i)}}\qquad (1\le i\le m).
\end{equation}
Thus each monomial with nonzero coefficient has odd degree in
every column and degree at most one in each row. It must therefore
involve at least $m$ different rows. This proves the proposition
if $2d<m$.

Choose any row $r_0$ occurring in such a monomial. Its coefficient
is invariant under $O(W)$ and is alternating and quadratic in
$u_0,\ldots,u_m$. Taking $y=z_{r_0}$, we see that it is linear in
$y$ and of degree one or two in each of the remaining $z_r$. We have checked
the vanishing conditions for all these arguments, including $y$.
Since $m+1\ge2$, Lemma~\ref{l:orth} implies that the coefficient
is zero. Thus every coefficient of $\Psi_\tau$ is zero, contrary to our
choice of the arguments.
\end{proof}

\begin{proof}[Proof of Theorem~\ref{th:n}]
It follows from Propositions~\ref{p:inclusion} and~\ref{p:vanishing}
that $\mathcal T_m=\mathcal T_{m-1}$ for every $m\ge1$. Now, by
Lemma~\ref{l:degree}, any tensor satisfying the hypotheses of the
theorem belongs to $\mathcal T_{n-1}$ and hence to $\mathcal T_0$. The
assertion follows from Proposition~\ref{p:two}.
\end{proof}

\section{Cotton--York and the oriented problem}\label{sec:three}

Let us see how the same method gives Lovelock's classification
in dimension three \cite{L76,Al}.

\begin{proposition}\label{p:three}
On oriented three-manifolds of fixed signature a basis of
$\mathcal T_2$ is given by $g$, $G$ and the Cotton--York tensor $Y$.
With $\omega=\vol_g$ and $\eta^{123}=1/\omega_{123}$ in oriented
coordinates, we put
\begin{equation}\label{eq:cotton}
 S_{ij}=R_{ij}-\tfrac14 Rg_{ij},\qquad
 Y^{ij}=\eta^{ikl}\nabla_k S_l{}^j ,
\end{equation}
where $\eta$ is the alternating trivector dual to $\omega$.
\end{proposition}

\begin{proof}
If $m>0$, then $m\le2$. Now $N_2=1$ and $N_1=3$, so that the only
possibility allowed by \eqref{eq:bound} is $m=1$, $d=0$. According to
Proposition~\ref{p:inclusion}, it suffices to prove that the dimension
of $(\Div^{0,1})^{\SO(V,g_0^{-1})}$ is at most one and to exhibit a
tensor of order three.

Choose a non-null $p=p_1$ with $W=p^\perp$ definite. Such a choice is
possible in any signature. Since $V/\R p\simeq W$, an invariant $C$
gives an alternating bilinear form on $\Sym^2 W$. A rotation through a
right angle in $W$ fixing $p$ is a proper isometry. On $\Sym^2 W$ it
fixes the metric line and acts as $-1$ on the plane of trace-free
tensors. Thus the form is determined by its restriction to this plane,
which leaves at most one parameter. Its value for the chosen $p$
determines $\Psi_C$ on an open cone by proper isometries and cubic
homogeneity in $p$, and hence everywhere by polynomiality.

Let us check that the Cotton--York tensor has the required properties.
Clearly $Y$ is natural and changes sign on reversing the orientation.
Its trace vanishes by the symmetry of $S$. Since
$\omega_{iab}\eta^{ikl}=\delta^{kl}_{ab}$, the contracted Bianchi
identity gives
\[
 \omega_{iab}Y^{ia}=\nabla_a S_b{}^a-\nabla_b\tr S=0 ,
\]
which proves the symmetry. To compute the divergence, recall that in
dimension three we have
\[
 R_{abik}=g_{ai}S_{bk}-g_{ak}S_{bi}+g_{bk}S_{ai}-g_{bi}S_{ak}.
\]
Indeed the right hand side has Ricci contraction $S+(\tr S)g$. This
map on symmetric two-tensors is invertible. As the curvature tensors
belong to the six-dimensional space of symmetric forms on bivectors,
they are determined by their Ricci contraction. Since $\nabla\eta=0$,
on commuting covariant derivatives and applying the first Bianchi
identity we obtain
\[
 \nabla_iY^{ij}=\tfrac12\eta^{ikl}[\nabla_i,\nabla_k]S_l{}^j
 =\tfrac12\eta^{ikl}R^j{}_{bik}S_l{}^b=0 .
\]
For the last equality it suffices to substitute the preceding
expression for the curvature. Each term then contains a contraction of
$\eta$ with the symmetric tensor $S$ or $S^2$.

Finally, put $g_0=\operatorname{diag}(s_1,s_2,s_3)$, $s_i=\pm1$, and
consider near the origin the metric $g=g_0+(z^1)^3(\dd z^2)^2/6$. Its
two-jet at the origin coincides with that of the flat metric. By
\eqref{eq:R}, the only independent nonzero derivative of the curvature
is $\partial_1R_{1212}=-1/2$, so that $Y^{32}(0)=\partial_1
S_2{}^2(0)=-s_1s_2/4$.

We can thus subtract a unique multiple of $Y$ so as to obtain a tensor
independent of the third derivatives of the metric, by
\eqref{eq:normal}. Proposition~\ref{p:two} gives the two remaining
generators $g,G$.
\end{proof}

Let us collect the results obtained for oriented manifolds.

\begin{theorem}\label{th:oriented}
On oriented manifolds of dimension $n\le4$ and fixed signature, a
basis of the vector space of natural symmetric divergence-free
two-tensors of order at most three is given by
\[
 \begin{array}{ll}
       g          & \text{if } n=1,2,\\
       g,\ G,\ Y  & \text{if } n=3,\\
       g,\ G,\ H  & \text{if } n=4 .
 \end{array}
\]
Here $Y$ is the Cotton--York tensor \eqref{eq:cotton} and $H$ is
Lovelock's tensor \eqref{eq:var}.
\end{theorem}
\begin{proof}
For $n=1,2$, the bound $m<n$ and, for $n=2$, the symmetry with
respect to the origin imply $m=0$. We apply
Proposition~\ref{p:two}. The remaining assertions are
Proposition~\ref{p:three} and Theorem~\ref{th:4}.
\end{proof}

\section{The hypothesis of symmetry}\label{sec:nonsymmetric}

At second order the hypothesis of symmetry in Theorem~\ref{th:n}
is superfluous \cite{L72,N}. At third order we used it in the
proof of Proposition~\ref{l:skew}, when we wrote
$2E^{ab}\nabla_a\xi_b=E^{ab}(\Lie_\xi g)_{ab}$. Let us see what
happens if we omit it. We take the divergence in the first index.

\begin{proposition}\label{p:forms}
In any dimension $n\ge4$ and for any signature, the vector space of
natural divergence-free two-forms of order at most three is
infinite-dimensional, even if naturality is required with respect to
all local diffeomorphisms.
\end{proposition}
\begin{proof}
Let us first consider dimension four. Choose a local orientation
and put
\[
 \chi=\tr_{\Lambda^2}(\star\cR^2),\qquad
 \alpha=\star(\dd R\wedge\dd\chi).
\]
On reversing the orientation, both $\chi$ and the Hodge operator
change sign. Thus $\alpha$ is independent of the choice of
orientation. It is of order at most three and its divergence
vanishes, since $\dd\star\alpha=s\,\dd(\dd R\wedge\dd\chi)=0$.

To see that $\alpha$ is nonzero in any signature, let $e^1,\ldots,e^4$
be an oriented orthonormal coframe, with $g_0^{-1}(e^i,e^i)=s_i=\pm1$.
Put $v=e^2+e^4$ and take
\[
 g_1=0,\qquad g_2=(e^1)^2\otimes(e^2)^2,\qquad
 g_3=(e^1+e^3)^2\otimes v^3+(e^3)^2\otimes(e^4)^3 .
\]
Write $\omega_1=e^1\wedge e^2$, $\omega_2=(e^1+e^3)\wedge v$ and
$\omega_3=e^3\wedge e^4$. Identifying two-forms with their duals by
means of $g_0$, we obtain from \eqref{eq:R}
\[
 -2\cR=\omega_1\otimes\omega_1,\qquad
 -2\nabla\cR=v\otimes\omega_2\otimes\omega_2
                  +e^4\otimes\omega_3\otimes\omega_3 .
\]
As $R=2\tr\cR$, $\langle\omega_1,\omega_2\rangle=s_1s_2$,
$\langle\star\omega_1,\omega_2\rangle=s$ by \eqref{eq:star},
and $\langle\omega_1,\omega_3\rangle=0$, we have
\[
 \dd R=-\langle\omega_2,\omega_2\rangle v-s_3s_4e^4,\qquad
 \dd\chi=\tfrac12s_3s_4v .
\]
Hence $\dd R\wedge\dd\chi=\tfrac12e^2\wedge e^4$. Thus $\alpha$ has
order three, since it vanishes for the same two-jet if we put $g_3=0$.

To pass to higher dimensions, let $(\eta_i)$ be an orthonormal
basis of two-forms and put $\sigma_i=\langle\eta_i,\eta_i\rangle$.
Consider the four-form
\[
             \Pi=\sum_i\sigma_i\,\cR\eta_i\wedge\cR\eta_i .
\]
This contraction is independent of the basis. In fact, if
$\Omega^a{}_b$ are the curvature two-forms, then
$\tr(\Omega\wedge\Omega)=-2\Pi$, as one sees by taking for $\eta_i$
the exterior products of an orthonormal coframe. Thus $\Pi$ is a
constant multiple of the first Pontryagin form. In dimension four,
\eqref{eq:star} and the self-adjointness of $\cR$ give
$\Pi=s\chi\,\vol_g$.

In any dimension $n\ge4$ put
\[
 X^{cab}=\Pi^{dcab}\nabla_d R,\qquad
 J^{ab}=\nabla_c X^{cab}=(\nabla_c\Pi^{dcab})\nabla_d R .
\]
The Hessian of $R$ disappears by skew-symmetry. As $X$ is alternating,
\[
 \nabla_a J^{ab}=\tfrac12[\nabla_a,\nabla_c]X^{cab}
               =\tfrac12 R^b{}_{eac}X^{cae}=0 .
\]
Indeed, the two Ricci contractions vanish by symmetry and the last
one by the first Bianchi identity.

In dimension four $J$ is $s\alpha$ with both indices raised.
For a signature $(p,q)$ choose $p'\le p$, $q'\le q$ with
$p'+q'=4$ and take the product of our example of signature
$(p',q')$ with a flat metric of signature $(p-p',q-q')$.
Both $R$ and $\Pi$ are pulled back from the first factor, and so
is $J$ after lowering the indices. Thus $J$ has order three.

Finally, $J^{ab}\nabla_a R=0$, so that $\psi(R)J$ has zero divergence
for any smooth function $\psi$. Replacing $g_2$ by $t g_2$ in our
example multiplies both $R=-s_1s_2$ and $J$ by $t$. Hence the tensors
$R^jJ$, $j\ge0$, are linearly independent. Moreover, $e^R J$ is not
polynomial in the second derivatives of the metric.
\end{proof}

\begin{remark}
Suppose that naturality is required with respect to all local
diffeomorphisms. For $n\le2$ symmetry is superfluous. Indeed, the argument
of Lemma~\ref{l:degree} uses only the first index and gives degree
at most $n-1$ in $g_3$. For $g_1=0$ this degree is even by symmetry
with respect to the origin. Hence we are reduced to second order
by \eqref{eq:normal}, and we apply \cite[Theorem~5.3]{N}.

For $n=3$ the degree is at most two. If $E$ is skew-symmetric, then
$D_3^2E$ evaluated on $h_i\otimes p_i^3$, $i=1,2$,
annihilates both $p_1$ and $p_2$ by \eqref{eq:div}. A bivector in
dimension three with this property is zero for independent $p_1,p_2$.
By polarization and parity we are again reduced to second order,
so $E=0$. For a general two-tensor the divergence identity controls only
the sum of the divergences of its two parts. We do not know whether
symmetry follows in dimension three. With an orientation,
$\star\dd R$ is already a nonzero example in that dimension.
\end{remark}
\begingroup
\small
\setstretch{1}
\titlespacing*{\section}{0pt}{1.2\baselineskip}{.65\baselineskip}
\section*{Funding}
{\centering
The research of both authors was supported by FEDER/AEI/MICINN\\
through the SIGA project (grant \mbox{PID2022-142024NB-I00}).\par}

\section*{Declaration of generative AI and AI-assisted technologies
in the manuscript preparation process}
During the preparation of this work the authors used ChatGPT
(OpenAI) to develop arguments concerning jets and orthogonal
invariants, to explore examples, to locate references and to draft
and revise the manuscript. They also used Claude (Anthropic),
including Fable~5.2, to review earlier drafts and to identify
steps requiring further justification. The authors take full
responsibility for the content of this article.

\phantomsection
\addcontentsline{toc}{section}{References}
\fontsize{10.5pt}{12.6pt}\selectfont

\endgroup
\end{document}